\documentclass[11pt]{article}        

\usepackage{etoolbox}
\usepackage{hyperref}

\usepackage{amsthm,amssymb}
\usepackage{nicematrix}
\usepackage{graphicx}
\usepackage{comment}
\usepackage{graphicx}

\usepackage{amscd,amssymb}
\usepackage{amsmath}
\usepackage{tikz}
\usepackage{tikz-3dplot}
\usepackage{tikz-cd}
\usepackage{faktor}

\newtheorem{theorem}{Theorem}[section]

\newtheorem{lemma}[theorem]{Lemma}
\newtheorem{prop}[theorem]{Proposition}

\newtheorem{corollary}[theorem]{Corollary}

\theoremstyle{definition}
\newtheorem{defi}[theorem]{Definition}
\newtheorem{remark}[theorem]{Remark}

\newtheorem{Question}{Question}

\newtheorem*{example*}{Example}

\def\R{\mathbb{R}}
\def\Z{\mathbb{Z}}

\newcommand{\norm}[1]{\|#1\|}

\newcommand{\vol}{\operatorname{vol}}

\newcommand{\p}{\partial}

\makeatletter
\newcommand{\tpitchfork}{%
  \vbox{
    \baselineskip\z@skip
    \lineskip-.52ex
    \lineskiplimit\maxdimen
    \m@th
    \ialign{##\crcr\hidewidth\smash{$-$}\hidewidth\crcr$\pitchfork$\crcr}
  }%
}

\definecolor{mymagenta}{RGB}{139, 39, 95}
\definecolor{myblue}{RGB}{52,105,165}

\makeatother

\title{The Weinstein conjecture for Euler fields in\\ dimension three}

\date{}

\author{Robert Cardona}

\newcommand{\Addresses}{{
  \bigskip
  \footnotesize

  R.~Cardona, \textsc{Departament de Matem\`atiques i Inform\`atica, Universitat de Barcelona, Gran Via de Les Corts Catalanes 585, 08007 Barcelona, Spain; Centre de Recerca Matemàtica, Campus de Bellaterra, Edifici C, 08193, Barcelona, Spain.}\par\nopagebreak
  \textit{E-mail address}: \texttt{robert.cardona@ub.edu}
}}

\begin{document}
\maketitle

\begin{abstract}
We prove that every nonvanishing steady solution of the Euler equations on a closed oriented three-manifold, endowed with any metric, admits a periodic orbit unless the manifold is a torus bundle over the circle, and characterize the aperiodic examples. The set of such vector fields strictly contains that of Reeb-like fields of stable Hamiltonian structures, the largest class for which such a result was previously known. For an aperiodic solution, we decompose the manifold along finitely many invariant tori into regions where it is Reeb-like (for a contact form), admits a global cross section, or is integrable, and then adapt arguments from the stable Hamiltonian setting. As a corollary, we prove the existence of periodic orbits for nonvanishing steady Euler flows on solid tori which are tangent to the boundary.
\end{abstract}

\section{Introduction}

Unless otherwise stated, and throughout this article, we work on closed, connected, oriented three-manifolds, and all vector fields are smooth.

\paragraph{Context.} The existence of periodic orbits is a central problem in low-dimensional conservative dynamics, where both area-preserving diffeomorphisms and volume-preserving vector fields admit a Hamiltonian interpretation. In the setting of flows, a classical instance of this problem is the Weinstein conjecture, which asserts that the Reeb vector field of any contact form on a closed manifold admits a periodic orbit. In dimension three, the conjecture was proved in full generality by Taubes \cite{T}, following earlier results of Hofer \cite{Hof}. Regarding multiplicity, the existence of at least two simple periodic orbits was proved in \cite{CGH}. The stronger two-or-infinity dichotomy, introduced by Hofer, Wysocki and Zehnder \cite{HWZ1,HWZ2}, was established under various hypotheses \cite{CGHP,CDR,CGHHL}, with two very recent independent proofs in full generality \cite{CGE,LL}.
\medskip

Reparametrizations of Reeb fields, also known as Reeb-like fields, form a distinguished class of volume-preserving vector fields. These are precisely the vector fields $X$ for which there exists a contact form $\alpha$ satisfying
$$\alpha(X)>0,\qquad \iota_Xd\alpha=0.$$
A natural generalization is obtained by dropping the contact condition on $\alpha$ while retaining the assumption that $X$ preserves a volume form. Such a one-form $\alpha$ is called a \emph{stabilizing one-form}, and the resulting class consists of the set of Reeb-like fields of stable Hamiltonian structures or, equivalently \cite{Re}, the set of volume-preserving geodesible vector fields. This class arises naturally in Hamiltonian dynamics \cite{HZ}.

For this larger class, a version of the Weinstein conjecture was proven by Hutchings and Taubes \cite{HT} (and independently by Rechtman under some hypotheses \cite{Re}). Namely, any such field admits a periodic orbit as long as the ambient manifold is not a torus bundle over $S^1$. In \cite{CR}, with Rechtman, besides establishing a two-or-infinity analog in this setting (with some non-degeneracy hypotheses), we completely characterized those aperiodic Reeb-like fields of stable Hamiltonian structures in terms of suspensions of aperiodic diffeomorphisms of the torus and the annulus. Whether a similar periodic orbit existence result holds for arbitrary smooth nonvanishing volume-preserving vector fields remains an intriguing open question. Counterexamples exist in the $C^1$ category \cite{Kup}.
\medskip

From the viewpoint of hydrodynamics, Reeb-like fields of contact forms and, more generally, of stable Hamiltonian structures are particularly interesting because they are stationary solutions of the Euler equations for an ideal incompressible fluid for a suitable choice of Riemannian metric \cite{EG, Re}. They thus belong to the following more general class of vector fields.
\begin{defi}
A nonvanishing vector field $X$ on $M$ is called Euler (or Eulerizable) if it satisfies the stationary Euler equations for some ambient Riemannian metric.
\end{defi}
Recall that, for a fixed Riemannian metric $g$, the stationary Euler equations are
$$ \begin{cases}
    \nabla_XX=-\nabla p\\
    \mathcal{L}_X\mu=0
\end{cases},$$
where $p$ is the pressure function and $\mu$ is the Riemannian volume form. Euler fields admit an intrinsic characterization in terms of differential forms \cite{PRT}. A nonvanishing volume-preserving vector field $X$ is Euler if and only if there exists a one-form $\alpha$ such that
$$\alpha(X)>0,\qquad \text{and} \qquad \iota_Xd\alpha\ \text{is exact}.$$
We call such a one-form \emph{adapted} to the Euler field $X$, and a metric such that $g(X,\cdot)=\alpha$ and such that the Riemannian volume is one preserved by $X$ makes the field a stationary solution to the equations. Once an adapted one-form has been fixed, the function $B$ determined up to an additive constant by
$$\iota_Xd\alpha=-dB$$
is called (due to its hydrodynamic interpretation) the associated \emph{Bernoulli function}. The question of the existence of periodic orbits for
steady Euler flows on the three-sphere can be traced back to Etnyre and Ghrist \cite{EG} (see also \cite[Problem~4]{EPS}). The results of Hutchings and Taubes and of Rechtman naturally lead to the following more general question (see, e.g., \cite{TdL}).
\begin{Question}\label{q:weinstein}
Does every Euler field on a closed
oriented three-manifold admit a periodic orbit unless
the ambient manifold is a torus bundle over the circle?
\end{Question}
The existence of periodic orbits is particularly interesting for stationary solutions on Riemannian manifolds where ideal fluids are typically considered, like the round sphere or the flat torus (which is also covered by our main result through the classification of aperiodic Euler fields). The class of Euler fields is strictly larger than that of volume-preserving geodesible fields, as shown by Cieliebak and Volkov \cite{CV2}, and evidence for a positive answer to this question is the fact that Euler fields cannot realize plugs \cite{PRT}, the only known method to construct aperiodic fields in the three-sphere.
\medskip 

Considerable progress on this question has been made in the real-analytic setting, where both the vector field and the underlying Riemannian metric are assumed to be analytic. Before the Weinstein conjecture was settled in full generality in dimension three, Etnyre and Ghrist \cite{EG} proved that every nonvanishing analytic steady Euler flow on the three-sphere admits a periodic orbit, building on Hofer's work \cite{Hof}. As observed by Torres de Lizaur \cite{TdL}, the arguments of Rechtman \cite{Re} for analytic geodesible fields yield a positive answer to Question \ref{q:weinstein} in the analytic setting. Subsequently, Cieliebak and Volkov \cite[Corollary~1.3 and Remark~2.2]{CV2} established the same conclusion under the weaker assumption that only the Bernoulli function is analytic. We refer to \cite{TdL} for an alternative proof for analytic Euler fields. 

A key ingredient in these results is the stratified geometry of the singular level sets of the Bernoulli function. The main difficulty in extending them to the general case lies in the potentially much more complicated topology of these sets. Even under the assumption of aperiodicity, one cannot a priori rely on the existence of a stratification. A singular level may contain noncompact regular surfaces accumulating on the critical set, and the set of critical values may be uncountable.  These phenomena prevent a direct adaptation of the arguments available in the analytic setting.

\paragraph{Results.} In this work, we answer Question \ref{q:weinstein} affirmatively in the general smooth setting. In fact, the classification of aperiodic Reeb-like fields of stable Hamiltonian structures established in \cite{CR} extends to aperiodic Euler fields. 
\begin{theorem}\label{thm:main}
Let $X$ be an Euler field on a closed oriented three-manifold $M$. Then $X$ admits a periodic orbit unless one of the following holds.
\begin{enumerate}
\item $M$ is a three-torus or a positive parabolic torus bundle over $S^1$, and $X$ is orbit equivalent to the suspension of an aperiodic area-preserving diffeomorphism of the torus.
\item $M$ is a positive hyperbolic torus bundle over the circle, $X$ admits no global cross section, and after cutting $M$ along an invariant torus, the induced field is orbit equivalent to the suspension of an irrational pseudorotation of the annulus that is a rigid rotation near the boundary and has a quadratic irrational rotation number.
\end{enumerate}
\end{theorem}
For completeness, we recall the terminology used in the statement. A torus bundle over the circle with monodromy \(A\in SL(2,\mathbb Z)\) is called positive parabolic if \(\operatorname{tr}A=2\) and \(A\neq\mathrm{Id}\), and positive hyperbolic if \(\operatorname{tr}A>2\). A global cross section is a closed embedded surface transverse to $X$ and intersecting each of its orbits, and a pseudorotation of the annulus is an area-preserving diffeomorphism of the closed annulus \(\mathbb A=S^1\times[0,1]\), isotopic to the identity, whose rotation set consists of a single irrational number.
\medskip

We also consider the existence of periodic orbits on solid tori, a problem of particular interest in hydrodynamics and magnetohydrodynamics. A consequence of Theorem \ref{thm:main} is that steady Euler flows always admit a periodic orbit in this case, generalizing Etnyre and Ghrist's result for the analytic setting \cite{EG2}. 

\begin{corollary}\label{cor:solid_torus}
Every Euler field on a solid torus, tangent to its boundary, admits a periodic orbit.
\end{corollary}

\paragraph{Summary of the proof.}
Our strategy is to show that an aperiodic Euler field admits a finite decomposition along invariant tori into regions on which it is Reeb-like, a suspension, or integrable. The main challenge is to construct such a decomposition without making any assumptions about the singular levels of the Bernoulli function.
\medskip

Let $X$ be an aperiodic Euler field with adapted one-form $\alpha$, Bernoulli function $B$ and invariant volume form $\mu$. We assume that $B$ is nonconstant, since the constant case follows from the results for stable Hamiltonian structures. Set $\omega=\iota_X\mu$ and let $Y$ be the vorticity field, defined by $\iota_Y\mu=d\alpha$. The latter commutes with $X$ and thus together they generate an $\R^2$-action on $M$. On the critical set $K=\operatorname{Crit}(B)$, which may have nonempty interior, we have $Y=hX$, where $h=\frac{\alpha(Y)}{\alpha(X)}$.

We use the functions $B$ and $h$ to remove from $M$ a countable family of pairwise disjoint integrable regions of $X$. Their complement $D$, a set with potentially wild behavior, is contained in the union of the singular levels of $B$ (see Figure \ref{fig:bad_set}). Our goal is to construct a compact neighborhood of $D$, bounded by finitely many invariant tori, on which there exists a one-form $\lambda$ satisfying
$$\lambda(X)>0,\qquad d\lambda=c\omega,$$
where $c$ is locally constant.
\medskip

The first step is to establish two properties of $D$. Using the $\R^2$-action and the aperiodicity of $X$, we show that $h$ is constant on $S\cap K$ for every connected component $S$ of $D$, even though $S\cap K$ need not be connected. We also show that the regular part $D\setminus K$ of $D$ has zero volume.
\medskip

The second step is inspired by an argument of Hutchings and Taubes \cite[Sections~5.3--5.6]{HT} and Rechtman \cite[Section~6]{Re}. Given a stable Hamiltonian structure $(\lambda,\omega)$ with $d\lambda=f\omega$, they construct a closed one-form positive on the Reeb field near the zero set of $f$ by subtracting from $\lambda$ a uniformly small primitive of a $C^0$-small exact two-form.

In our setting, allowing the differential of the resulting one-form to be a locally constant multiple of $\omega$ leads to a different cohomological argument. More importantly, the two-form $d\alpha-c\omega$ cannot in general be made uniformly small, since
$$\iota_X(d\alpha-c\omega)=-dB,$$
and $D$ may contain regular points of $B$. The crucial observation is that, by a standard Hodge estimate and the Sobolev embedding theorem, smallness in the $L^p$-norm for some $p>3$ is sufficient to obtain a $C^0$-small primitive.
\medskip

To achieve this, we approximate $D$ from above by a nested sequence of better-behaved compact domains $D_n$ bounded by finitely many invariant tori. We construct globally defined exact two-forms that agree with $d\alpha-c_n\omega$ on $D_n$, for suitable locally constant functions $c_n$. The constancy of $h$ on $S\cap K$ provides pointwise control of these forms on $D_n\cap K$, while the volume of $D_n\setminus K$ tends to zero. Combining these estimates yields the desired $L^p$-smallness and hence the existence of the form $\lambda$.
\medskip

Finally, on each connected component of $D_n$, the form $\lambda$ is either a contact form or a closed one-form. Since the complement of $D_n$ consists of finitely many integrable regions, we can adapt the arguments of \cite{HT,Re,CR} to conclude the proof of Theorem \ref{thm:main}.
\medskip

The proof also shows that no connected component of a regular level of the Bernoulli function of an aperiodic Euler field on a closed three-manifold can be separating. This observation, combined with a doubling argument, allows us to deduce Corollary \ref{cor:solid_torus}.

\paragraph{Acknowledgments.} The author is grateful to Kai Cieliebak, Daniel Peralta-Salas, Ana Rechtman, and Francisco Torres de Lizaur for helpful discussions about this problem over the past few years, particularly to Ana, who already suggested years ago that it should be possible to make the Euler field geodesible in a neighborhood of the bad set. 

The author also acknowledges partial support from the AEI grant PID 2023-147585NA-I00, the Departament de Recerca i Universitats de la Generalitat de Catalunya (2021 SGR 00697), and the Spanish State Research Agency, through the Severo Ochoa and María de Maeztu Program for Centers and Units of Excellence in R\&D (CEX2020-001084-M).

\paragraph{AI disclosure.} This research was developed with the assistance of generative AI tools. Starting from the author's notes on earlier attempts at the problem, these tools were used to explore various approaches and to develop intermediate arguments. Notably, the pivotal idea of estimating the $L^p$-norm for the correcting two-forms, instead of their $C^0$-norm, to deal with the regular parts of the singular set was suggested by an AI tool. The manuscript is written by the author, and AI tools were used to proofread and code the figures in TikZ, which were originally hand-drawn by the author.

\section{Setup}
In this preliminary section, we state some standard facts about an Euler field that will be used throughout, and set up some notation. 
\medskip

Let $X$ be an Euler vector field. That is, we have a one-form $\alpha$ and a volume form $\mu$ such that $\alpha(X)>0$, $\iota_Xd\alpha=-dB$ and $d\iota_X\mu=0$. We denote by $\omega$ the two-form $\iota_X\mu$, and by $Y$ the vorticity field, that is, the unique vector field such that $\iota_Y\mu=d\alpha$.

For a smooth function $f$, we denote by
$\operatorname{Crit}(f)$ its critical set, and by
$\operatorname{sing}(f)$ and $\operatorname{reg}(f)$
its sets of critical and regular values, respectively. We fix the notation
$$K=\operatorname{Crit}(B), \qquad U=M\setminus K, \qquad h=\frac{\alpha(Y)}{\alpha(X)}.$$
The fields $X$ and $Y$ commute, since 
$$\iota_{[X,Y]}\mu=\mathcal{L}_Xd\alpha=d(\iota_Xd\alpha)=0.$$
Hence, their joint flow defines an $\R^2$-action 
\begin{align*}
\Phi: M\times \R^2 &\longrightarrow M\\
	  (x, (u,v)) &\longmapsto \varphi^u_X\circ \varphi^v_Y (x),
\end{align*}
for which we will use the notation $\Phi_{(u,v)}$ for $\varphi_X^u\circ \varphi_Y ^v$.  The function $B$ is a first integral of both $X$ and $Y$, as follows by contracting the equation $\iota_Xd\alpha=-dB$ with $X$ and $Y$, respectively. In particular, both $K$ and $U$ are invariant under $\Phi$.

Along $K$ we have $Y=hX$ (equivalently, $d\alpha=h\omega$). Since $K$ is invariant under the flow of $X$, the identity $d\alpha=h\omega$ along $K$ can be differentiated along $X$. Since $\mathcal L_Xd\alpha=\mathcal L_X\omega=0$, it follows that $X(h)\omega=0$ on $K$. Thus, the function $h$ is constant along the orbits of $X$ in $K$.

Lastly, the identity $Y=hX$ along $K$ implies that
\begin{equation}\label{eq:degenerate_action}
    \Phi_{(v_1,v_2)}(x)=\varphi^{v_1}_X\circ\varphi_{hX}^{v_2}(x)=\varphi_X^{v_1+v_2 h(x)}(x), \quad \text{for any }x\in K.
\end{equation}

\section{A decomposition of $M$}

The goal of this section is to prove the following theorem, which allows us to deduce the main results from previously existing arguments in the stable Hamiltonian setting \cite{HT, CR}. By cutting open $M$ along a two-sided embedded surface $\Sigma$, we mean replacing $\Sigma$ by two copies of itself, one for each side, thus obtaining a compact manifold with boundary. If $\Sigma$ is invariant under $X$, the resulting manifold naturally inherits a vector field tangent to its boundary. The same construction applies to finitely many pairwise disjoint two-sided embedded surfaces.

\begin{theorem}\label{thm:decomposition}
    Let $X$ be an aperiodic Euler field on a closed three-manifold $M$, and suppose that for some adapted one-form the Bernoulli function is nonconstant. There exist finitely many pairwise disjoint tori $T_1,\ldots,T_k$, each invariant under $X$ and contained in an integrable region of the field, such that the following holds. Let $N$ be any of the compact connected components obtained from cutting open $M$ along these tori. Then either $N\cong T^2\times I$ and each torus fiber is invariant under $X$, or there exists a one-form $\lambda$ on $N$ such that $\lambda(X)>0$ and $d\lambda=c\omega$ for some constant $c$.
\end{theorem}

By an integrable region of $X$, we mean an open subset of $M$ diffeomorphic to $T^2\times I$, where $I$ is an open interval and $X$ is tangent to each torus fiber. In particular, $X$ takes the form \eqref{eq:integrable} in suitable coordinates.

\subsection{Removing integrable regions}

From now on, we let $X$ be as in the hypotheses of Theorem \ref{thm:decomposition}. The starting point is to localize as much as possible the set where we do not control the dynamics of $X$. For this, we will identify two families of integrable
regions associated to the functions $B$ and $h$,
respectively. 

The first set of such regions is given by the Bernoulli function, as in Arnold's structure theorem
for steady Euler flows \cite{AK}. For each connected component of $\R\setminus \operatorname{sing}(B)$, we call each connected component of its preimage a $B$-domain. As is well known, a connected component of the preimage of regular values of a first integral of a nonvanishing volume-preserving vector field is of the form $T^2$ times an open interval, where the latter is parametrized by the value of $B$.

The second set of such regions will be given by the function $h$. Indeed, in the interior of $K$, the function $h$ is the proportionality factor between $d\alpha$ and $\omega$. In particular, it is a first integral there, and it might have regular regions completely contained in $\operatorname{int}K$. The following proposition allows us to identify these domains well.

\begin{prop}\label{prop:boundary_K}
    For every interval of regular values of $h$ avoiding $h(\partial K)$, each component of the preimage intersecting $K$ is contained in its interior, and is a product of $T^2$ with an interval. The set $h(\partial K)\subset \R$ is nowhere dense.
\end{prop}
\begin{proof}
 Let $t$ be a regular value of $h$, and let $\Sigma$ be a connected component of $h^{-1}(t)$ intersecting $K$. Then $\Sigma$ is an embedded surface in $M$. Consider the compact subset
 $$C=\Sigma \cap K.$$
 Since $h$ is a first integral of $X$ along $K$, and $K$ is invariant, the set $C$ is a compact invariant set of $X$. Using an auxiliary Riemannian metric on $M$, consider $X_\Sigma$ to be the orthogonal projection of $X$ onto $\Sigma$. Along $C$, we have $X_\Sigma=X$. Now, the compact invariant set $C$ of the surface vector field $X_\Sigma$ contains a minimal closed invariant set $\tilde C\subset C$. By Schwartz's theorem \cite{Sch}, it is necessarily a fixed point, a periodic orbit, or the whole surface (which then is a torus). Since $X_\Sigma$ has no fixed point or periodic orbit in $C$, we conclude that $\tilde C=C=\Sigma\cong T^2$. In particular, $\Sigma\subset K$. If the regular value avoids $h(\partial K)$, we must have $\Sigma\subset \operatorname{int} K$. It is now classical that for an interval of regular values we get a trivial fibration as claimed.
  \medskip

 For the second statement, we proceed as follows. Let $I$ be an open interval of regular values of $h$. Then $h^{-1}(I)$ is a finite disjoint
union of products $\Sigma_i\times I$, with connected fibers. Denote by $V_1,\ldots,V_k$ those connected components intersecting $K$. By the preceding paragraph, each $V_i$ is diffeomorphic to $T^2\times I$, and each of its fibers is either entirely contained in $K$ or disjoint from $K$. Hence, for each $V_i$, there exists a subset $A_i\subset I$, closed in $I$, such that $K\cap V_i=T^2\times A_i$. In addition, since each $V_i$ is open in $M$, we have
 $$\partial K\cap V_i=T^2\times \partial A_i,$$
and thus
  $$h(\partial K)\cap I=\bigcup_{i=1}^k \partial A_i,$$
where $\partial A_i$ is the boundary of $A_i$ in $I$.
It follows that $h(\partial K)\cap I$ is nowhere dense, for any interval of regular values. We conclude that $h(\partial K)$ is nowhere dense in the set of regular values of $h$. Since the regular values of $h$ form an open dense subset of $\R$ by Sard's theorem and compactness, we conclude that $h(\partial K)$ is nowhere dense in $\R$.
\end{proof}

Now, for each connected component of 
$$\R\setminus \left(\operatorname{sing}(h)\cup h(\partial K)\right),$$ 
we consider any connected component of its preimage intersecting $K$ (which is then contained in its interior by Proposition \ref{prop:boundary_K}). It is also of the form $T^2$ times an open interval, where the latter is now parametrized by the value of $h$. We call such components $h$-domains. Together with $B$-domains, they give a family of pairwise disjoint open subsets of $M$, and hence there are at most countably many of them. Consider the union
$$\mathcal{T}=\bigcup_{i} U_i,$$
where the $U_i$ range over these two families of connected open subsets of $M$ invariant under $X$ and $Y$, and the index set is either $\{1,\ldots,N\}$ for some $N>0$, or $\mathbb{N}\setminus \{0\}$. We identify each $U_i$ with $T^2\times (a_i, b_i)$, for some $a_i, b_i\in \R$.

\begin{lemma}\label{lem:integrable_domains}
On each $U_i$, let $s=B$ or $s=h$ according to whether $U_i$ is a
$B$-domain or an $h$-domain. Then
\begin{equation}\label{eq:ds_wedge}
    ds\wedge\omega=ds\wedge d\alpha=0.
\end{equation}
Moreover, there are coordinates $(x,y)$ in which
\begin{equation}\label{eq:integrable}
     X=f(x,y,s)\left(\frac{\partial}{\partial x}
 +\tau\frac{\partial}{\partial y}\right)
\end{equation}
for some smooth $f>0$ and some constant $\tau\in\R\setminus\mathbb{Q}$.
\end{lemma}
\begin{proof}
Both $X$ and $Y$ are tangent to the level sets of $s$, which implies
\eqref{eq:ds_wedge}.
The existence of the coordinates follows from Sternberg's theorem (the parametric version, see e.g. \cite[Theorem~10]{Ca}) and the fact that the slope is irrational by aperiodicity.
\end{proof}

\subsection{The singular set $D$}

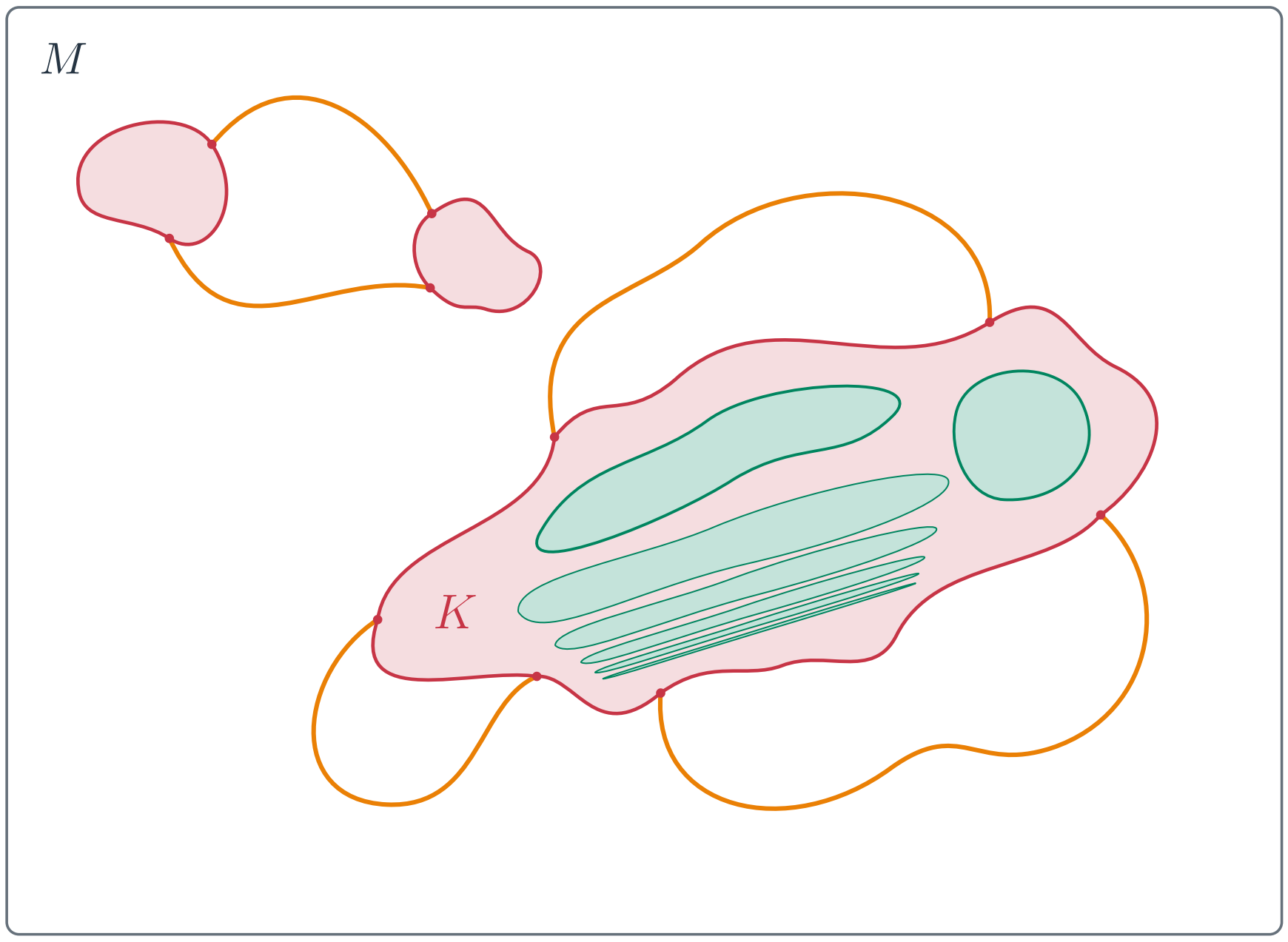
\begin{figure}[!ht]
  \centering
  \definecolor{critical}{HTML}{C73546}
  \definecolor{regular}{HTML}{EA8005}
  \definecolor{domain}{HTML}{00855F}
  \definecolor{ink}{HTML}{253442}
  \tikzset{
   K/.style={draw=critical,fill=critical!17,line width=.85pt},
   H/.style={draw=domain,fill=domain!23,line width=.7pt},
   arcB/.style={draw=regular,line width=1.1pt},
   endpoint/.style={fill=critical,draw=none}}
  \resizebox{.82\linewidth}{!}{%
    \begin{tikzpicture}[text=ink,line cap=round,line join=round]
    \draw[ink!70,line width=.65pt,rounded corners=3pt] (0,0) rectangle (11,8);
    \node at (.49,7.56) {$M$};
    \begin{scope}[shift={(2.65,6.15)},rotate=-12]
    \coordinate (a) at (-1,.47); \coordinate (b) at (.98,.28);
    \coordinate (c) at (1.1,-.35); \coordinate (d) at (-1.19,-.4);
    \draw[arcB] (a) .. controls (-.5,1.42) and (.41,1.04) .. (b);
    \draw[arcB] (d) .. controls (-.44,-1.38) and (.14,-.38) .. (c);
    \path[K] (a) .. controls (-1.33,.79) and (-2.23,.38) .. (-2.05,-.13)
     .. controls (-1.95,-.47) and (-1.55,-.26) .. (d)
     .. controls (-.82,-.55) and (-.58,.05) .. (a) -- cycle;
    \path[K] (b) .. controls (1.4,.74) and (1.48,.21) .. (1.87,.13)
     .. controls (2.14,.06) and (1.99,-.47) .. (1.61,-.43)
     .. controls (1.43,-.41) and (1.4,-.54) .. (c)
     .. controls (.88,-.21) and (.81,.12) .. (b) -- cycle;
    \foreach \p in {a,b,c,d} \fill[endpoint] (\p) circle (1.15pt);
    \end{scope}
    \begin{scope}[shift={(6.47,3.58)},rotate=17]
    \coordinate (A) at (-1.46,1.19); \coordinate (B) at (2.42,1.04);
    \coordinate (C) at (2.85,-.83); \coordinate (D) at (-1.23,-1.19);
    \coordinate (E) at (-2.21,-.74); \coordinate (F) at (-3.38,.13);
    \draw[arcB] (A) .. controls (-1.34,2.4) and (-.44,2.1) .. (.24,2.42)
     .. controls (1.25,2.89) and (2.82,2.18) .. (B);
    \draw[arcB] (C) .. controls (3.3,-1.6) and (2.82,-2.61) .. (1.85,-2.63)
     .. controls (1.16,-2.64) and (1.19,-2.15) .. (.48,-2.39)
     .. controls (-.55,-2.75) and (-1.61,-2.15) .. (D);
    \draw[arcB] (E) .. controls (-2.76,-.8) and (-3.01,-1.69) .. (-3.77,-1.42)
     .. controls (-4.61,-1.12) and (-4.17,-.1) .. (F);
    \path[K] (F) .. controls (-3.05,.82) and (-1.78,.44) .. (A)
     .. controls (-.97,1.52) and (-.9,1.11) .. (-.32,1.36)
     .. controls (.71,1.85) and (1.39,.75) .. (B)
     .. controls (3.12,1.23) and (3,.67) .. (3.35,.35)
     .. controls (3.87,-.13) and (3.34,-.67) .. (C)
     .. controls (2.29,-1.18) and (1.38,-.76) .. (.86,-1.31)
     .. controls (.55,-1.63) and (.24,-1.24) .. (-.16,-1.27)
     .. controls (-.5,-1.29) and (-.73,-1.02) .. (D)
     .. controls (-1.91,-1.48) and (-1.88,-.82) .. (E)
     .. controls (-2.72,-.5) and (-3.87,-.57) .. (F) -- cycle;
    \foreach \p in {A,B,C,D,E,F} \fill[endpoint] (\p) circle (1.15pt);
    \path[H] (-1.83,.43) .. controls (-1.31,.93) and (-.79,.72) .. (-.16,.94)
     .. controls (.44,1.15) and (1.86,.75) .. (1.38,.51)
     .. controls (.86,.24) and (.58,.56) .. (-.09,.39)
     .. controls (-.68,.22) and (-2.16,.08) .. (-1.83,.43) -- cycle;
    \path[H] (1.91,.37) .. controls (2.13,.77) and (2.93,.59) .. (2.98,.12)
     .. controls (3.04,-.35) and (2.59,-.64) .. (2.09,-.46)
     .. controls (1.79,-.35) and (1.75,.09) .. (1.91,.37) -- cycle;
    \foreach \y/\w/\r in {-.16/1.94/.207,-.53/1.72/.105,-.735/1.55/.054,-.855/1.46/.027,-.927/1.41/.012}{
     \begin{scope}[shift={(-.26,\y)},xscale=\w,yscale=\r]
     \path[draw=domain,fill=domain!23,line width=.36pt] (-1,0)
     .. controls (-.97,1.45) and (-.41,.63) .. (-.05,1)
     .. controls (.38,1.38) and (1,.83) .. (1,0)
     .. controls (1,-.86) and (.56,-1.22) .. (.03,-.87)
     .. controls (-.49,-.54) and (-.95,-1.63) .. (-1,0) -- cycle;
     \end{scope}
    }
    \node[text=critical,font=\large] at (-2.72,0) {$K$};
    \end{scope}
    \end{tikzpicture}%
  }
  \caption{Schematic representation of $D$. The uncolored parts of $M$ are the $B$-domains. The orange arcs depict the
  regular part of the singular levels of $B$, the critical set $K$ is in red (which includes the green parts contained in it). }
  \label{fig:bad_set}
\end{figure}

The ``singular set'' where we do not control the dynamics of $X$ is thus
$$D=M\setminus \mathcal{T}=B^{-1}(\operatorname{sing}(B))\setminus \left(h^{-1}\left(\operatorname{reg}(h)\setminus h(\partial K)\right)\cap K \right),$$
or, in words (and using Proposition \ref{prop:boundary_K}), $D$ is the union of the singular level
sets of $B$ after removing all the $h$-domains. It is invariant under both $X$ and $Y$, and it is pictured schematically in Figure \ref{fig:bad_set}, where it corresponds to the red region $K$ with the $h$-domains (in green) removed, together with the orange arcs, which represent regular parts of singular level sets of $B$. 

A first important property that we will need concerns the measure of the regular part $D\cap U$ of the bad set.

\begin{lemma}\label{lem:regular_part_D_zero_volume}
The volume measure of $D\cap U$ is zero.
\end{lemma}
\begin{proof}
By construction, we have $B(D)\subset B(K)$, and by Sard's theorem, the set of critical values $\operatorname{sing}(B)=B(K)$ has Lebesgue measure zero in $\R$.
Since $B$ is everywhere regular on $U$, we can cover $U$ by
countably many coordinate charts $V$ with coordinates $(x,y,s)$
such that $s=B$. Write the volume form in $V$ as
$$\mu=\rho(x,y,s)dx\wedge dy\wedge ds,$$
for some positive function $\rho$. The set $D\cap V$ is contained in
$\R^2\times B(K)$, so we have
$$\operatorname{vol}(D\cap V)
\leq \int_{B(K)\cap B(V)}
\left(\int_{V_s}\rho(x,y,s)\,dx\,dy\right)ds=0,$$
where $V_s=\{(x,y)\mid (x,y,s)\in V\}$, and where we used that $B(K)$ has zero measure. Since there are countably many charts, it follows that $\operatorname{vol}(D\cap U)=0$.
\end{proof}

The second key property concerns the behavior of $B$ and, most importantly, of $h$ on the connected components of $D$.

\begin{prop}\label{prop:h_constant_in_K}
Let $S$ be a connected component of $D$. Then $B$ is constant on $S$, and $h$ is constant on $S\cap K$.
\end{prop}
Notice that, even though $S$ is connected, the set $S\cap K$ is not connected in general. Indeed, for example, the closure of a regular part of a critical level set of $B$ in $S$ could intersect different components of $K$. The content of the proposition is that the values of $h$ on its different connected components nevertheless agree.
\begin{proof}
The first statement is immediate: the set $B(S)$ is connected and lies in the set $B(K)$ of zero Lebesgue measure in $\R$. It follows that $B(S)$ is a single point, which we denote by $b$.
\medskip

For the second one, observe first that
$$
h(D\cap K)\subset h(\partial K)\cup\operatorname{sing}(h).
$$
Both sets on the right-hand side are compact and nowhere dense, by Proposition \ref{prop:boundary_K} and Sard's theorem, respectively. Consequently, $h(D\cap K)$ is nowhere dense. Assume that $S\cap K\neq \emptyset$, since otherwise there is nothing to prove. We now study the part where $S$ is regular, namely, $S\cap U$. If $S\cap U=\emptyset$, then $h(S)$ is connected and contained in $h(D\cap K)$. Since the latter is nowhere dense, $h(S)$ is a single point. 

Otherwise, the nonempty set $S\cap U$ is a possibly disconnected and noncompact embedded surface in $M$, and it is properly embedded in $U$. For the rest of the proof, we denote by $O$ the orbit of the joint action at some point $x\in S\cap U$.

\paragraph{Step 1: each joint orbit is a connected component of $S\cap U$.}
We claim that $O$ is a connected component of $S\cap U$.
To prove it, notice first that since $D$ is invariant under the action and each joint orbit is connected, the set $S$ is invariant too. Moreover, since $B$ is preserved by $X$ and $Y$, the set $U$ is invariant under the action, which shows that $O\subset S\cap U$. 

To see that $O$ is open in $U\cap B^{-1}(b)$ (and thus in $S\cap U$, and in $S$ as well), we use that $X$ and $Y$ are everywhere independent in $U$ and tangent to the level sets of $B$, and thus that the orbit map is locally a diffeomorphism onto an open subset of this surface.  In addition, since the orbits of the action in $U\cap B^{-1}(b)$ give a partition of it, the complement of $O$ in this surface is a union of open sets (the complementary orbits in the partition) and thus $O$ is closed in $U\cap B^{-1}(b)$. Since $U\cap B^{-1}(b)$ is closed in $U$, it follows that $O$ is closed in $U$ and hence properly embedded in it. In particular, $O$ is connected, open and closed in $S\cap U$: it is a connected component of it.

According to the rank of the stabilizer of the action along $O$, we know that $O$ is diffeomorphic to either a torus, an open cylinder or a plane. A torus cannot occur, since that would imply immediately that $O$ is also closed in $S$ and hence $S=O$, and thus that $S\cap K=\emptyset$, which we know is not the case.

\paragraph{Step 2: $h$ takes a single value on $\partial O$.} As shown above, any orbit $O$ is properly embedded in $U$. Since it is non-compact, it follows that its topological boundary $\partial O=\overline{O}\setminus O$ (relative to $S$) is contained in $K$, and since $S$ is closed and invariant, we must have $$\partial O\subset S\cap K.$$ 
In particular, since $O\subset U$, every point in $\partial O$ is not in the interior of $K$, that is, the boundary $\partial O$ must actually be contained in $S\cap \partial K$. Let us now treat each type of orbit separately. 
\medskip

If $O$ is diffeomorphic to a plane, choose a diffeomorphism $\psi:\R^2\longrightarrow O$, and then its boundary can be described as
$$\partial O=\bigcap_{n\geq1}
\overline{\psi(\mathbb R^2\setminus B_n(0))},$$
where the closure is taken in $M$. Each set in this intersection is compact and connected, and thus $\partial O$ is connected. Since $h(\partial K)$ is nowhere dense by Proposition \ref{prop:boundary_K}, the set $h(\partial O)$ is a point. 
\medskip

If $O$ is a cylinder, the set $\partial O$ might have two connected components, and it is no longer clear why $h$ should take a single value on it. We make an identification
$$O\cong \R^2/\Z v,$$ 
where $v=(v_1,v_2)$ is some vector generating the stabilizer group of any point in $O$ (in particular, $v$ also generates the stabilizer of any other point in the orbit). We thus have
\begin{equation}\label{eq:action}
    \Phi_v(x)=x,\qquad \text{for all } x\in O.
\end{equation}
Notice that $v_2\neq 0$, since otherwise the equation above implies that $\varphi_X^{v_1}(x)=x$, which is forbidden because $X$ is aperiodic.

By the continuity of the global action, Equation \eqref{eq:action} holds for any point $x\in \partial O$ too. At this point, recall that the action degenerates along $K$, namely, we have $Y=hX$ and by Equation \eqref{eq:degenerate_action} we get
$$\varphi_X^{v_1+v_2h(x)}(x)=x, \qquad \text{for } x\in \partial O.$$
But this implies that $X$ admits a periodic orbit, unless $v_1+v_2h(x)=0$. That is, we have $h(x)=\frac{-v_1}{v_2}$ at every point of $\partial O$, which proves that $h$ takes a single value on it.

\paragraph{Step 3: separating $S$.} We are now ready to prove that $h$ takes a single value in $S\cap K$. Suppose, by contradiction, that there exist
$x_-,x_+\in S\cap K$ such that $h(x_-)<h(x_+)$.
Since $h(D\cap K)$ is nowhere dense, we can choose
$$t_0\in (h(x_-),h(x_+))\setminus h(D\cap K).$$
By connectedness of $S$, the set
$$C=h^{-1}(t_0)\cap S$$
is nonempty. Moreover, it is a compact subset of $U$
by the choice of $t_0$. 
Since the joint orbits in $S\cap U$ form a partition of $S\cap U$ into relatively open subsets of $S$, compactness of $C$ implies that only finitely many of them intersect $C$. Denote them by $O_1,\ldots,O_k$, and we have 
$$C=\bigsqcup_{j=1}^k h^{-1}(t_0)\cap O_j.$$ 
Consider the set 
$$A= S\setminus \bigcup_{j=1}^k O_j,$$
which is compact and disjoint from $\{h=t_0\}$. It splits in two compact sets 
$$A_-=\{x\in A \mid h(x)<t_0\}, \qquad \text{and} \qquad A_+=\{x\in A \mid h(x)>t_0\},$$
and both are non-empty. Indeed, the points $x_-, x_+$ satisfy $h(x_-)<t_0<h(x_+)$, and since $x_-, x_+\in S\cap K$ these points do not belong to any of the orbits $O_j\subset S\cap U$. In particular, we have $x_-\in A_-$ and $x_+\in A_+$.

Since $\partial O_j\subset S\cap K\subset A$ and $h$ is constant on $\partial O_j$ by step 2, for any $j$ we have
$$\partial O_j\subset A_-, \qquad \text{or} \qquad \partial O_j\subset A_+.$$ Hence, we can consider
$$S_-=A_- \cup \bigcup_{\substack{1\leq j \leq k\\ \partial O_j\subset A_-}} \overline{O_j}, \qquad \text{and} \qquad S_+=A_+\cup \bigcup_{\substack{1\leq j \leq k\\ \partial O_j\subset A_+}} \overline{O_j}.$$
These are disjoint, compact, and nonempty, and cover $S$. The situation is sketched in Figure \ref{fig:separation}. 

\begin{figure}[!ht]
  \centering
  \definecolor{critical}{HTML}{C73546}
  \definecolor{regular}{HTML}{EA8005}
  \definecolor{crossing}{HTML}{00855F}
  \definecolor{ink}{HTML}{253442}
  \begin{tikzpicture}[text=ink,line cap=round,line join=round,
      endset/.style={draw=critical,fill=critical!17,line width=.75pt},
      orbit/.style={draw=regular,line width=1.15pt}]
    \draw[->,ink!75] (.58,.55) -- (.58,4.93) node[above] {$h$};
    \draw[ink!65,densely dashed] (.58,2.75) -- (10.72,2.75);
    \node[anchor=east,fill=white,inner sep=1pt] at (.5,2.75) {$t_0$};
    \foreach \x/\y/\sign/\side/\idx in {3.15/2.75/1/-/1,8.35/2.75/-1/+/2}{
      \begin{scope}[shift={(\x,\y)},yscale=\sign]
        \path[endset] (-1.47,-1.34)
          .. controls (-2.05,-1.28) and (-2.26,-1.91) .. (-1.84,-2.05)
          .. controls (-1.48,-2.17) and (-1.22,-1.96) .. (-.98,-1.99)
          .. controls (-.5,-2.05) and (-.32,-1.41) .. (-.89,-1.46)
          .. controls (-1.12,-1.48) and (-1.22,-1.31) .. (-1.47,-1.34) -- cycle;
        \path[endset] (1.47,-1.34)
          .. controls (1.79,-1.35) and (2.18,-1.58) .. (1.94,-1.94)
          .. controls (1.74,-2.24) and (1.26,-2.17) .. (1.07,-2.03)
          .. controls (.86,-1.88) and (.48,-2.04) .. (.53,-1.72)
          .. controls (.59,-1.36) and (1.12,-1.33) .. (1.47,-1.34) -- cycle;
        \draw[orbit] (-1.47,-1.34)
          .. controls (-1.09,-1.05) and (-1.29,-.51) .. (-1.08,0)
          .. controls (-.86,.54) and (-.67,1.31) .. (.07,1.31)
          .. controls (.86,1.31) and (.86,.5) .. (1.08,0)
          .. controls (1.32,-.55) and (.97,-1.02) .. (1.47,-1.34);
        \foreach \a in {-1,1}{
          \fill[critical] (1.47*\a,-1.34) circle (1.35pt);
          \filldraw[fill=crossing,draw=white,line width=.5pt]
            (1.08*\a,0) circle (2.15pt);
        }
        \node[text=critical] at (-1.33,-1.73) {$A_{\side}$};
        \node[text=critical] at (1.33,-1.73) {$A_{\side}$};
        \node[text=regular!82!black] at (0,.74) {$O_{\idx}$};
      \end{scope}
    }
    \node[text=crossing,fill=white,inner sep=2pt] at (5.75,2.75) {$C$};
    \draw[ink!70,rounded corners=3pt] (0,0) rectangle (11,5.5);
\node[anchor=south east,text=ink] at (10.85,.15) {$M$};
  \end{tikzpicture}
  \caption{The separation of $S$ under the assumption that $h$ takes
  values on both sides of $t_0$ on $S\cap K$. The green dots represent
  intersections with $C=S\cap h^{-1}(t_0)$. Although the orange orbits
  cross this level, $\partial O_1\subset A_-$ and $\partial O_2\subset A_+$.}
  \label{fig:separation}
\end{figure}
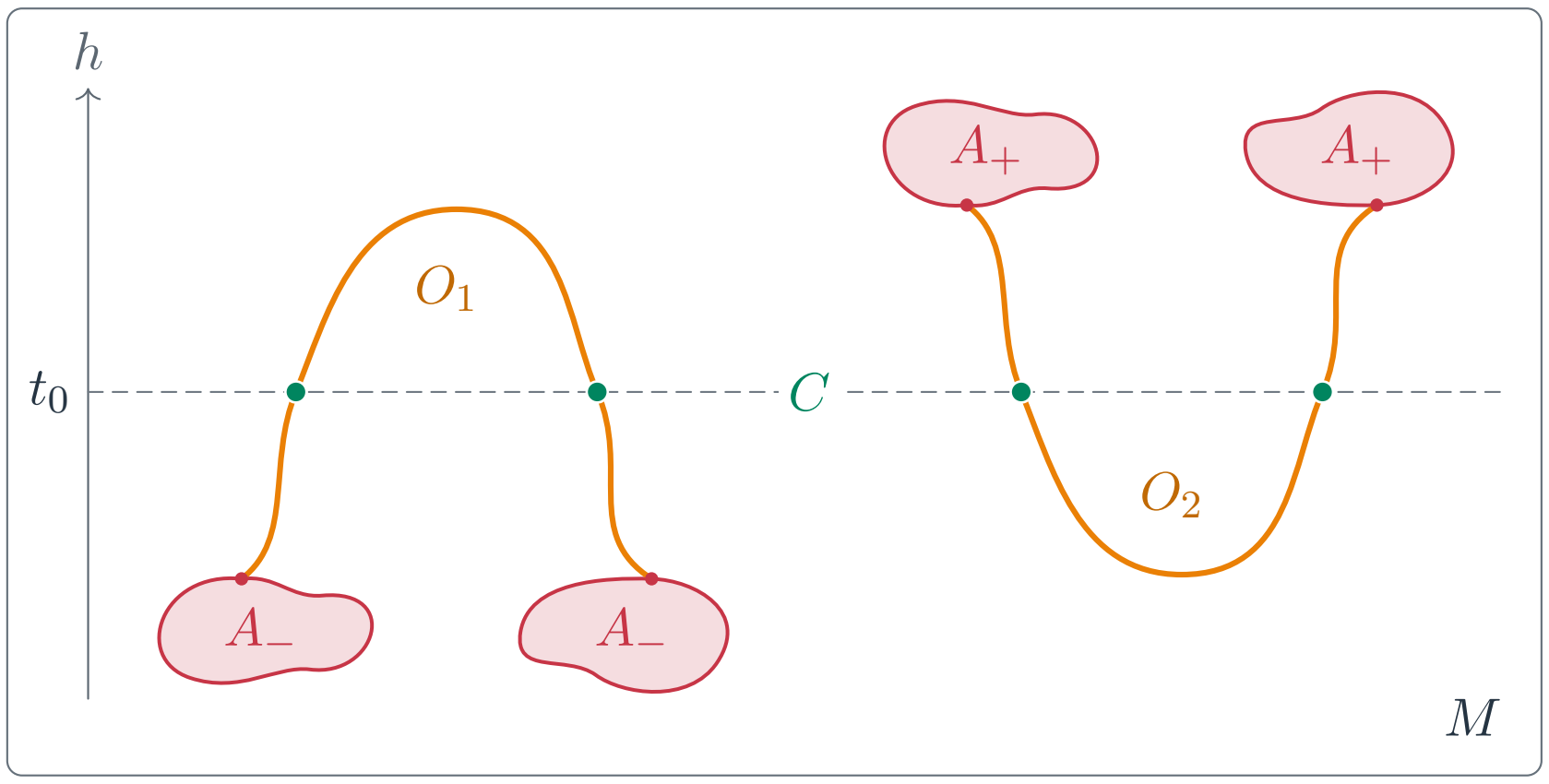

We have thus shown that $S$ is the union of two nonempty disjoint closed sets, which contradicts the connectedness of $S$ and concludes the proof.
\end{proof}

\subsection{Nested neighborhoods of $D$}

We now construct a nested sequence of compact domains $D_n$ with boundary consisting of invariant tori of $X$, whose intersection recovers $D$. At each step, we remove slightly smaller versions of finitely many of the domains $U_i$. More precisely, for each $U_i$, choose a strictly decreasing sequence 
$$(\delta_n^i)_{n\geq1} \xrightarrow[n\rightarrow \infty]{} 0$$
of positive numbers satisfying $\delta_n^i<(b_i-a_i)/2$. We then consider the sets
$$D_n= M\setminus \bigcup_{i\leq n} U_i^n,$$
where
$$U_i^n = T^2\times (a_i+\delta_n^i, b_i-\delta_n^i)\subset U_i.$$
These are nested, i.e., $D_{n+1}\subset D_n$. Their intersection satisfies $ \bigcap_{n=1}^\infty D_n=D$, and each has finitely many connected components. 

Our main goal is to show that for $n$ large enough, each component $P$ of $D_n$ admits a one-form $\lambda$ such that
$$\lambda(X)>0, \quad \text{and} \quad d\lambda=c\omega,$$
for some constant $c$. Concretely, we would like to find a small correcting one-form $\nu$, so that
\begin{equation}\label{eq:correction_two_form}
    \eta:=d\alpha- c\omega=d\nu, \qquad \text{for some } c\in \R
\end{equation}
holds on each connected component $P$ of $D_n$. Indeed, if $\nu$ is small in the $C^0$-norm, we have that $\lambda=\alpha-\nu$ still evaluates positively on $X$ in $D_n$.

A first step in this direction is that, by Proposition \ref{prop:h_constant_in_K}, we know that
$h$ is constant on $S\cap K$ for every connected
component $S$ of $D$. The following lemma shows that the oscillation of $h$ on $P\cap K$ tends to zero uniformly over the connected components $P$ of $D_n$, where the oscillation of $h$ on a non-empty set $A$ is defined as
$$\operatorname{osc}_A(h):=\sup_A h - \inf_A h.$$ 
That is, the constancy of $h$ persists up to an error on the connected components of $D_n$, with an error that is uniform over all components.
\begin{lemma}\label{lem:osc_bound}
We have
$$\lim_{n\to\infty}
\max_{P\in\pi_0(D_n)} \operatorname{osc}_{P\cap K}(h)=0,$$
where, by convention, if $P\cap K$ is empty the oscillation is zero.
\end{lemma}
\begin{proof}
Fix $\varepsilon>0$ and consider the sets
\[
 A_n=\bigcup_{P\in\pi_0(D_n)}
 \{(x,y)\in(P\cap K)^2\mid |h(x)-h(y)|\geq\varepsilon\}.
\]
Each $A_n$ is compact, since $D_n$ has finitely many components, each of which is compact. Moreover, $A_{n+1}\subset A_n$ since each component of $D_{n+1}$ lies in
a component of $D_n$.

Suppose by contradiction that all the $A_n$ are nonempty. Hence, there exists $(x,y)\in\bigcap_n A_n$. Let $P_n$ be the connected component of $D_n$ containing $x$ and $y$. Again, since each connected component of $D_{n+1}$ is contained in a component of $D_n$, it follows that $P_{n+1}\subset P_n$. We have thus a nested sequence of compact connected sets $P_n$, so their
intersection $\bigcap_{n} P_n$ is a connected subset of $D$ containing both $x$ and $y$. This implies that the points $x$ and $y$ belong to $S\cap K$ for some connected component $S$ of $D$. By Proposition \ref{prop:h_constant_in_K}, $h(x)=h(y)$, contradicting
$|h(x)-h(y)|\geq\varepsilon$. Hence $A_n$ is empty for all sufficiently
large $n$, for every $\varepsilon>0$.
\end{proof}

Lemma \ref{lem:osc_bound} implies that, for a connected component $P$ of $D_n$, if we choose some value $t_P\in h(P\cap K)$ whenever $P\cap K\neq\emptyset$, the two-form $d\alpha-t_P\omega$ can be made uniformly small on $P\cap K$ by the small oscillation of $h$. However, we have no analogous pointwise control on $P\cap U$, the part of $P$ contained in the regular region of $B$.

But, as explained in the introduction, we only need to bound the $C^0$-norm of the primitive $\nu$ to keep $\alpha-\nu$ positive on $X$, not that of the two-form $d\alpha-t_P\omega$. Hence, we can directly try to find an exact two-form $\eta$ satisfying Equation \eqref{eq:correction_two_form}, and, most importantly, having a small $L^p$-norm for some $3<p<\infty$. Then we can always find a small $C^0$-primitive, as the following lemma shows. From now on, we fix a Riemannian metric on $M$, which, for simplicity, we assume has Riemannian volume $\mu$.

\begin{lemma}\label{lem:primitive}
For a fixed metric, for any $3<p<\infty$ there exists a constant $C_p$ such that every smooth exact two-form $\eta$ on $M$ admits a smooth primitive $\nu$ satisfying
$\|\nu\|_{C^0}\le C_p\|\eta\|_{L^p}$.
\end{lemma}
\begin{proof}
By Hodge decomposition, there exists a smooth coexact one-form $\nu$ such that $d\nu=\eta$. In particular, $d^*\nu=0$ and $\nu$ is orthogonal to the space of harmonic one-forms. By \cite[Corollary 4.12 and inequality (5.5)]{Sc}, we have
$$\|\nu\|_{W^{1,p}}
\leq C_p\left(\|d\nu\|_{L^p}+\|d^*\nu\|_{L^p}\right)
=C_p\|\eta\|_{L^p}.$$
Since $p>3$, the result follows from the Sobolev embedding $W^{1,p}\hookrightarrow C^0$.
\end{proof}
We are thus left with the task of finding an exact two-form $\eta$ such that Equation \eqref{eq:correction_two_form} holds on each connected component of $D_n$ (for possibly different constants), for some $n$, and whose $L^p$-norm can be chosen arbitrarily small. As we said, this is plausible near $D_n\cap K$ by the low oscillation of $h$. For $D_n\cap U$, where the correction $\eta$ is potentially large in the $C^0$-topology, we will be able to control its $L^p$-norm because its volume shrinks to zero thanks to Lemma \ref{lem:regular_part_D_zero_volume}.

\begin{lemma}\label{lem:volume_convergence}
We have $\vol(D_n\cap U)\longrightarrow 0$ as
$n\longrightarrow\infty$.
\end{lemma}
\begin{proof}
Since the sets $D_n\cap U$ are decreasing and have finite volume, continuity from above of the measure and Lemma \ref{lem:regular_part_D_zero_volume} give
$$
\lim_{n\to\infty}\vol(D_n\cap U)
=\vol\left(\bigcap_{n=1}^{\infty}(D_n\cap U)\right)
=\vol(D\cap U)=0.
$$
\end{proof}

\subsection{Proof of Theorem \ref{thm:decomposition}}
Let us now proceed to implement our strategy to prove Theorem \ref{thm:decomposition}.
\paragraph{Step 1: Construction of an $L^p$-small closed two-form.} Fix $n$, and for every connected component $P$ of $D_n$, choose $t_P\in h(P\cap K)$ if $P\cap K\neq\emptyset$, and set $t_P=0$ otherwise. We first construct a global closed form $\kappa_n$ such that for every component $P$ of $D_n$, we have 
$$\kappa_n=d\alpha-t_P\omega.$$
For this, recall that every boundary torus of $P$ is contained in a regular domain $U_i$. In particular, for each boundary component $T\subset \partial P$  there is a collar neighborhood $T\times (-\delta,\delta)$ that is foliated by invariant tori of $X$, each given by either a level set of $B$ (if it is a $B$-domain), or a level set of $h$ (if it is an $h$-domain).  Consider a collar neighborhood $T\times (-\delta,\delta)$ of this type, where $q(s)$ is the coordinate in $(-\delta,\delta)$ (and $s$ is either $B$ or $h$), and $P$ intersects the collar along $T\times (-\delta,0]$. Consider a bump function $\chi(q)$, with values in $[0,1]$, equal to $1$ in $(-\delta,0]$ and to zero near $\delta$. By shrinking the pairwise disjoint collars enough, we can assume that their total volume is less than $\frac{1}{n}$. Consider now the form
$$\chi(q)(d\alpha-t_P\omega).$$
Doing this at every boundary component of each component $P$ of $D_n$, we construct a global form on $M$ defined as
$$
\kappa_n=
\begin{cases}
d\alpha-t_P\omega &\text{on each }P,\\
\chi(q)(d\alpha-t_P\omega)&\text{on each exterior collar of }P,\\
0&\text{elsewhere}.
\end{cases}
$$
It is closed globally, because on the collar 
$$d\kappa_n=q'(s)\chi'(q) ds\wedge (d\alpha-t_P\omega),$$ 
and the support of $\chi'(q)$ is contained in some $U_i$ where Equation \eqref{eq:ds_wedge} holds.  We then have
\begin{equation}\label{eq:norm_kappa}
    \norm{\kappa_n}^p_{L^p(M)}= \int_{D_n\cap K}|\kappa_n|^p \mu+ \int_{D_n\cap U} |\kappa_n|^p\mu + \int_{M\setminus D_n} |\kappa_n|^p\mu,
\end{equation}
and now come the crucial estimates. For the first term, observe that on each connected component $P$ of $D_n$ we have
$$\kappa_n=(h-t_P)\omega\qquad\text{on }P\cap K.$$
Since $t_P$ is a value attained there if $P\cap K\neq \emptyset$, we have by Lemma \ref{lem:osc_bound} that
$$|\kappa_n| \leq \operatorname{osc}_{P\cap K}(h)|\omega|, \qquad \text{in } P\cap K.$$
If we introduce the notation
$$\varepsilon_n:=\max_{P\in\pi_0(D_n)}
\operatorname{osc}_{P\cap K}(h),$$ 
we know that it tends to zero with $n$, and that
\begin{equation}\label{eq:1}
    \int_{D_n\cap K}|\kappa_n|^p \mu\leq \varepsilon_n^p \norm{\omega}_{L^p(M)}^p.
\end{equation}
For the second term in Equation \eqref{eq:norm_kappa}, on a connected component $P$, we have
\begin{align*}
    |\kappa_n|&\leq \norm{d\alpha}_{C^0}+|t_P|\norm{\omega}_{C^0},
\end{align*}
and thus we have a uniform bound 
\begin{align*}
    |\kappa_n|&\leq C_0,
\end{align*}
in $D_n$, where $C_0=\norm{d\alpha}_{C^0}+\norm{h}_{C^0}\norm{\omega}_{C^0}$. In particular, applying this bound in $P\cap U$, we have
\begin{equation}\label{eq:2}
    \int_{D_n\cap U} |\kappa_n|^p\mu \leq C_0^p\cdot \vol(D_n\cap U),
\end{equation}
which converges to zero by Lemma
\ref{lem:volume_convergence}. Lastly, for the third term in Equation \eqref{eq:norm_kappa}, we have
\begin{equation}\label{eq:3}
    \int_{M\setminus D_n} |\kappa_n|^p \mu \leq C_0^p\frac{1}{n}.
\end{equation}
Combining all three equations \eqref{eq:1}, \eqref{eq:2} and \eqref{eq:3}, we deduce that
$$\norm{\kappa_n}^p_{L^p(M)}\leq \varepsilon_n^p \norm{\omega}^p_{L^p(M)}+C_0^p\cdot \vol(D_n\cap U)+C_0^p\frac{1}{n},$$
which converges to zero with $n$.

\paragraph{Step 2: Correction of the cohomology class.} We are now left with one last issue: the cohomology class of $\kappa_n$ is in general not trivial. To correct it, we will leverage the freedom to choose the constant $c_P$ for which we want $d\alpha-c_P\omega$ to be small in the $L^p$-norm. Considering all the classes $[\kappa_n]$ for all $n$, by the finite dimensionality of $H^2(M;\R)$, we can find finitely many classes $[\kappa_{n_1}],\ldots,[\kappa_{n_r}]$ which are a basis for the space generated by all the $[\kappa_n]$. Recall now that for every smooth closed
one-form $\beta$, H\"older's inequality gives
$$
\left|\int_M\kappa_n\wedge\beta\right|
\leq \|\kappa_n\|_{L^p}\|\beta\|_{L^q}
\longrightarrow 0,
$$
where $1/p+1/q=1$. By Poincar\'e duality, it follows
that $[\kappa_n]\to0$ in $H^2(M;\R)$. In particular,
writing
$$
[\kappa_n]=\sum_{j=1}^r a_j^n[\kappa_{n_j}],
$$
we have $a_j^n\to0$ for every $j$.

We now proceed to correct the class of $\kappa_n$, but using the representatives $\kappa_{n_j}-d\alpha$ of $[\kappa_{n_j}]$. The reason to use these representatives is clear: their restriction to every sufficiently small piece is a constant multiple of $\omega$. Consequently, correcting the cohomology class only changes the constants in Equation \eqref{eq:correction_two_form}. Concretely, we consider
$$\widetilde \kappa_n= \kappa_n - \sum_{j=1}^r a_j^n (\kappa_{n_j}-d\alpha).$$
It is exact, and we have
$$
\norm{\widetilde\kappa_n}_{L^p}
\leq
\norm{\kappa_n}_{L^p}
+
\sum_{j=1}^r |a_j^n|
\norm{\kappa_{n_j}-d\alpha}_{L^p}
\longrightarrow 0.$$
We claim that it still satisfies Equation \eqref{eq:correction_two_form} for possibly different constants. Indeed, recall that for $n$ larger than the $r$ indices, each component $P$ of $D_n$ is contained in a component $P_j$ of $D_{n_j}$ for each $j=1,\ldots,r$. We then have 
$$\left(\kappa_{n_j}-d\alpha\right)|_P=-t_{P_j}\omega,$$
and thus the correction only changes the $\omega$ coefficient. Concretely, we have
$$\widetilde \kappa_n|_P=d\alpha - \left(t_P-\sum_{j=1}^r a_j^n t_{P_j}\right)\omega.$$
For $n$ large enough, by Lemma \ref{lem:primitive}, we can find a primitive $\nu_n$ of $\widetilde \kappa_n$ with sufficiently small $C^0$-norm so that $\lambda=\alpha-\nu_n$ satisfies $\lambda(X)>0$. On each connected component $P$ of $D_n$, we have $d\lambda=c_P\omega$, for some constant $c_P$. The tori $T_1,\ldots,T_k$ of the statement are the boundary components of $D_n$. Indeed, each connected compact manifold obtained by cutting open $M$ along these tori is either a compact integrable region $\overline {U_i^n}\subset U_i$, with $i\leq n$, or a connected component $P$ of $D_n$.

\section{Proof of the main results}

We can now proceed the proof of Theorem \ref{thm:main}.

\begin{proof}[Proof of Theorem \ref{thm:main}]
Assume that $X$ is aperiodic. If $B$ is constant, then $(\alpha,\omega)$ is a stable Hamiltonian structure whose Reeb vector field is a positive reparametrization of $X$. In this case, the result follows directly from \cite[Theorem 1.1]{HT} and \cite[Theorem C]{CR}.

In the following, we hence assume that $B$ is nonconstant. We claim that the decomposition provided by Theorem \ref{thm:decomposition} allows us to apply the arguments of \cite[Section 3]{CR} (and thus of \cite{HT}, on which these arguments build), since it decomposes the manifold into regions on which $X$ is either integrable, a suspension, or Reeb-like for a contact form. We make this more precise.
\medskip

Let $N$ be any of the compact manifolds obtained by cutting open $M$ along the tori $T_1,\ldots,T_k$. We claim that $N$ is diffeomorphic to $T^2\times I$ and that $X|_N$ is orbit equivalent to the suspension of a pseudorotation of the annulus which is a rigid rotation near the boundary.

This is immediate if $N$ is an integrable region, since aperiodicity of $X$ implies that the slope of $X$ is constant and irrational. In particular, there is an annular cross section and the first-return map is conjugate to a rigid rotation. Otherwise, there exists a one-form $\lambda$ on $N$ such that $$\lambda(X)>0,\qquad d\lambda=c\omega$$ for some constant $c$. In particular, $(\lambda,\omega)$ defines a stable Hamiltonian structure on $N$ whose Reeb vector field is a positive reparametrization of $X$. Moreover, since every boundary component of $N$ lies in an integrable region, by \cite[Theorem 3.3]{CV} we can find coordinates near each boundary component in which both $\lambda$ and $\omega$ are $T^2$-invariant.

If $c\neq 0$, the form $\lambda$ is a contact form and the claim follows from the proof of \cite[Lemma 3.1]{CR}. Indeed, the argument there only uses the contact structure on the piece, the invariant normal form near its boundary, and the nondegeneracy and finiteness of its periodic orbits (both of which hold automatically in the aperiodic setting). The solid torus alternative in that lemma cannot occur here, since $X|_N$ would then be orbit equivalent to the suspension of a diffeomorphism of the disk, which has a fixed point by Brouwer's theorem, contradicting the aperiodicity of $X$.

If $c=0$, the existence of a closed one-form positive on $X$ implies that $X|_N$ admits a global section by the classical Tischler argument (see, e.g., \cite[Section 5.6]{HT}). The claim then follows from the argument for the components of $N_0$ in the proof of \cite[Theorem 3.4]{CR}.

We have thus shown that $M$ is obtained by gluing finitely many copies of $T^2\times I$ along their boundary components. Since $M$ is closed and connected, it follows that $M$ is a torus bundle over the circle.
\medskip

Finally, cutting open $M$ along any one of the tori $T_i$, we obtain a manifold diffeomorphic to $T^2\times I$, decomposed into a finite chain of regions on each of which $X$ is orbit equivalent to the suspension of an irrational pseudorotation of the annulus that is a rigid rotation near the boundary. As explained in \cite[p.~250]{CR}, each of these pseudorotations extends to a pseudorotation of the torus, since it is a rigid rotation near the boundary. Consequently, \cite[Proposition~3.2]{CR} allows us to choose annulus-like sections on successive regions with matching boundary homology classes. The gluing argument in the proof of \cite[Theorem~3.4]{CR} then yields an annulus-like global section of the cut-open manifold, whose first-return map is aperiodic and thus an irrational pseudorotation (indeed, an area-preserving diffeomorphism of the annulus isotopic to the identity is a pseudorotation if and only if it has no periodic points). Since the torus $T_i$ is contained in an integrable region of $X$, we can assume that this pseudorotation is a rigid rotation near the boundary.
\medskip

It remains to determine the possible monodromies of the torus bundle. We argue similarly to \cite[Sections 3.3 and 3.4]{CR}. Denote by $\rho$ the irrational rotation number of the pseudorotation of the annulus, choosing a lift. In the coordinates induced by the suspension, the flow on both boundary tori is parallel to $(1,\rho)$. Let  
$$\varphi:T^2\longrightarrow T^2$$ 
be the gluing diffeomorphism and $A\in SL(2,\Z)$ the induced map on first homology. Since $\varphi$ identifies the oriented foliations induced by $X$ on both boundary components, and since any lift of $\varphi$ to $\R^2$ differs from its linear part by a bounded function, it follows that
$$A(1,\rho)=a(1,\rho)$$
for some $a>0$. That is, $A$ has an eigenvector of irrational slope and a positive eigenvalue. It follows that $A$ is either the identity or a positive hyperbolic matrix.

If $A$ is the identity, then $M$ is diffeomorphic to $T^3$. As in the proof of \cite[Theorem C, p.~254]{CR}, the two boundary components of the annulus-like section can be glued, after a suitable deformation, to obtain a global section diffeomorphic to a torus. This gives the first alternative of the statement.

Otherwise, $M$ is a positive hyperbolic torus bundle. Since $(1,\rho)$ is an eigenvector of a hyperbolic matrix in $SL(2,\mathbb{Z})$, the number $\rho$ is a quadratic irrational. Moreover, $X$ cannot admit a global section since, exactly as argued in the proof of \cite[Theorem C]{CR}, that would imply that the hyperbolic matrix $A$ admits an eigenvector with integer coordinates.
\end{proof}

\begin{remark}
The proof actually shows that if an aperiodic Euler field admits a nonconstant Bernoulli function, then the ambient manifold is either the three-torus or a positive hyperbolic torus bundle over the circle. In particular, on a positive parabolic torus bundle, every aperiodic Euler field has a constant Bernoulli function for any Riemannian metric for which it is a steady solution of the Euler equations.
\end{remark}

Let us now deduce Corollary \ref{cor:solid_torus} from Theorem \ref{thm:main}.

\begin{proof}[Proof of Corollary \ref{cor:solid_torus}]
Suppose that $X$ is an aperiodic Euler field on a solid torus $M$, tangent to its boundary.

If $B$ is constant, then we have that $d\alpha=h\omega$. Suppose first that $h$ is constant as well. In this case, if $h \neq 0$, the vector field is Reeb-like, which contradicts the Weinstein conjecture for solid tori \cite[Theorem~6.1]{EG2}. If $h=0$, Tischler's argument yields a global section diffeomorphic to a disk, and Brouwer's fixed point theorem yields a fixed point of the first-return map, which corresponds to a periodic orbit. If $h$ is nonconstant, we can reduce to a nonconstant $B$ with the following trick. The rescaled vector field $X'=\frac{X}{\alpha(X)}$ is also Euler: it preserves the volume form $\alpha(X)\mu$, and satisfies $e^h\alpha(X')>0$ and
$$\iota_{X'}d(e^h\alpha)=-d(e^h),$$
which gives a nonconstant Bernoulli function for the adapted form $e^h\alpha$.
\medskip

We are left with the case of a nonconstant Bernoulli function. Since $X$ is aperiodic, it is minimal in $\partial M$, and since $B$ is a first integral of $X$, it is constant on the boundary. Let $T$ be any connected component of a regular level of $B$ disjoint from $\partial M$. Since $H_2(M)=0$, the torus $T$ separates $M$, and we denote by $N$ the region bounded by $T$ and disjoint from $\partial M$.

Consider the double $\widehat N$ of $N$. In an integrable collar neighborhood $T^2\times[0,\varepsilon)$
of $\partial N$, with coordinate $s$ given by $B$ (up to sign and addition of a constant), write
$$X=X_s,\qquad \mu=ds\wedge\sigma_s,$$
where $X_s$ is tangent to the torus fibers and preserves the area form $\sigma_s$.

Let $f:[0,\varepsilon)\longrightarrow[0,\varepsilon)$ be a smooth function equal to zero near $0$ and to the identity near $\varepsilon$, and consider the map $F(x,s)=(x,f(s))$, extended by the identity to the rest of $N$. Replacing $X$ and $\mu$ in the collar by
$$\widetilde X=X_{f(s)},\qquad
\widetilde\mu=ds\wedge\sigma_{f(s)},$$ 
we obtain an aperiodic Euler field. Indeed, $\widetilde X$ preserves $\widetilde\mu$ and, since $dF(\widetilde X)=X\circ F$, we have
$$F^*\alpha(\widetilde X)>0,\qquad
\iota_{\widetilde X}dF^*\alpha=-d(B\circ F).$$
The vector field, one-form and volume form are now independent of the transverse coordinate near $\partial N$, so we can glue two copies of $N$ along their boundary (reversing the sign of the volume form on one of them), obtaining an aperiodic Euler field $\hat X$, one-form $\hat \alpha$, and volume form $\hat \mu$ on the double $\widehat N$. 
\medskip

Notice that every torus fiber in the collar is separating in $\widehat N$. Since the associated Bernoulli function $\hat B$ agrees with $B$ where $f$ is the identity,  we can choose a torus fiber $T'$ in the collar belonging to a regular level of $\hat B$. In the construction of Theorem \ref{thm:decomposition}, we choose $U_1$ to be the $\hat B$-domain containing $T'$. For $n$ large enough, we have $T'\subset U_1^n$, and hence both boundary components of $U_1^n$, which belong to the cutting tori of the decomposition provided by Theorem \ref{thm:decomposition}, are isotopic to $T'$ and thus separating. However, as shown in the proof of Theorem \ref{thm:main}, all the pieces of the decomposition are diffeomorphic to $T^2\times I$, and hence $\widehat N$ is a torus bundle over $S^1$ with the cutting tori as fibers. In particular, none of the cutting tori is separating, a contradiction.
\end{proof}

\bibliographystyle{amsalpha}
\bibliography{biblio}

\Addresses

\end{document}